\documentclass[11pt,a4paper]{amsart}
\usepackage[T1]{fontenc}
\usepackage{lmodern}
\usepackage{amsmath,amssymb}
\usepackage{microtype}
\usepackage[a4paper,textwidth=148mm,textheight=239mm,footskip=9mm,centering]{geometry}
\usepackage{xcolor}
\definecolor{linkblue}{RGB}{24,74,108}
\usepackage[colorlinks=true,allcolors=linkblue,pdfusetitle]{hyperref}

\newtheorem{theorem}{Theorem}
\newtheorem{corollary}[theorem]{Corollary}
\theoremstyle{remark}
\newtheorem{rem}[theorem]{Remark}
\newtheorem{ex}[theorem]{Example}

\newcommand{\R}{\mathbb{R}}
\newcommand{\G}{\mathcal{G}}
\newcommand{\arxiv}[1]{\href{https://arxiv.org/abs/#1}{arXiv:#1}}

\title{A primitive from one inequality}
\author{Patrik Lundstr\"om}

\date{}

\begin{document}

\begin{abstract}
Let $f$ be bounded on $[a,b]$. Consider all functions vanishing at $a$
whose secant slopes are bounded below by the infimum of $f$ on the
corresponding interval. We show that this class has a least element
in the pointwise order and that its secant slopes automatically
satisfy the corresponding upper bound. The proof uses linear extension
and imposes no regularity on the competing functions. We obtain the
least and greatest generalized primitives of a locally bounded function
on any nondegenerate interval, normalized at a prescribed point.
This yields a proof, independent of integration theory, that every
continuous function on an interval has an antiderivative.
\end{abstract}

\address{Department of Engineering Science,
University West, SE-46186 Trollh\"attan, Sweden}
\email{patrik.lundstrom@hv.se}

\maketitle

Let $I$ be a real interval containing at least two points. We call a function
$f\colon I\to\R$ \emph{locally bounded} if it is bounded on every compact
subinterval of $I$. For such an $f$, define
\[
  m(x,y) := \inf_{t\in I_{xy}}f(t) 
\quad \mbox{and} \quad
  M(x,y) := \sup_{t\in I_{xy}}f(t),
\]
where $I_{xy}$ is the closed interval with endpoints $x,y\in I$.
Following L\'opez Pouso~\cite[Def.~2.1]{LP11}, we call
a function
$F\colon I\to\R$ a \emph{generalized primitive} of $f$ if
\begin{equation}\label{eq:bounds}
  m(x,y)\leq \frac{F(y)-F(x)}{y-x}\leq M(x,y)
\end{equation}
for all $x,y \in I$ with $x \neq y$.
For $c\in I$, we say that $F$ is \emph{normalized at $c$} if $F(c)=0$.

Every primitive of $f$ satisfies~\eqref{eq:bounds} by the mean value
theorem. On compact intervals, so do the indefinite lower and upper
Darboux integrals~\cite[\S2]{LP11}. Alarc\'on-Athens~\cite[Thm.~4]{AA}
constructs generalized primitives on arbitrary intervals using lower sums.
In a different setting involving interval-valued functions,
Edalat and Lieutier~\cite[Prop.~5.12]{EL} construct least
and greatest primitives vanishing at a prescribed point.
Their construction uses Lebesgue integration.

Our construction is related to Peano's method of upper
solutions~\cite{Peano}. In his proof of Peano's existence
theorem, L\'opez Pouso~\cite[Thm.~3.1]{LP25} takes the
pointwise infimum of continuous functions satisfying
differential inequalities outside finite exceptional sets.
Here we impose only a lower bound on difference quotients,
without any regularity assumptions on the auxiliary functions.
The upper bound is then recovered by linear extension.
The construction is also related to Perron's use of infima
of endpoint values~\cite[\S\S2--3]{Perron}.
No partition sums are used.

\begin{theorem}\label{thm:existence}
Let $a<b$ and let $f\colon[a,b]\to\R$ be bounded.
Among all functions $g\colon[a,b]\to\R$ normalized at $a$
satisfying the lower bound in~\eqref{eq:bounds},
there is a least one in the pointwise order.
This function also satisfies the upper bound.
Dually, among all functions normalized at $a$ satisfying
the upper bound, there is a greatest one, which also
satisfies the lower bound.
\end{theorem}

\begin{proof}
For each $x\in[a,b]$, let $\G_x$ consist of all functions
$g\colon[a,x]\to\R$ with $g(a)=0$ and
\begin{equation}\label{eq:lower}
  g(v)-g(u)\geq m(u,v)(v-u)
  \quad \mbox{when} \quad a\leq u<v\leq x.
\end{equation}
The function $t\mapsto M(a,b)(t-a)$
belongs to $\G_x$, and $g(x)\geq m(a,x)(x-a)$
for every $g\in\G_x$. Thus we 
may define $F(x) := \inf_{g\in\G_x}g(x)$.
Clearly $F(a)=0$. Fix $a\leq x<y\leq b$. The restriction of each $g\in\G_y$ to $[a,x]$
belongs to $\G_x$. Therefore 
\[
  g(y)\geq g(x)+m(x,y)(y-x)\geq F(x)+m(x,y)(y-x).
\]
Taking the infimum over $g\in\G_y$ gives
$F(y)-F(x)\geq m(x,y)(y-x)$.
Thus $F\in\G_b$. Moreover, for every $H\in\G_b$
and every $t\in[a,b]$, we have $H|_{[a,t]}\in\G_t$,
so that $F(t)\leq H(t)$. Hence $F$ is the least
element of $\G_b$.
To prove the upper bound, extend $F|_{[a,x]}$ to a function $H$
on $[a,y]$ by setting
$H(t)=F(x)+M(x,y)(t-x)$ when $x\leq t\leq y$.
Clearly~\eqref{eq:lower} holds on $[x,y]$. For $u<x<v$,
the secant slope of $H$ on $[u,v]$ is a weighted average
of the slopes on $[u,x]$ and $[x,v]$, both of which are
at least $m(u,v)$. Thus $H\in\G_y$, and hence
$F(y)\leq H(y)=F(x)+M(x,y)(y-x)$.

The dual assertion follows by applying the construction
to $-f$ and observing that negation reverses the pointwise order.
\end{proof}

To pass from compact to arbitrary intervals, we use
standard extension and reflection arguments from the
theory of ordinary differential equations
(cf.~\cite[proof of Thm.~2.3]{LP13}
and~\cite[Eq.~(2.2)]{LP12}, respectively).

\begin{corollary}\label{cor:arbitrary}
Let $f\colon I\to\R$ be locally bounded and let $c\in I$.
The generalized primitives of $f$ normalized at $c$ have a least and a
greatest element in the pointwise order.
\end{corollary}

\begin{proof}
Set $F(c)=0$. For $b\in I$ with $b>c$, let $F_b$ be the
least generalized primitive on $[c,b]$ normalized at $c$.
By the construction in Theorem~\ref{thm:existence}, the value
$F_b(x)$ depends only on $f|_{[c,x]}$. Hence the functions
$F_b$ agree on overlaps. We may therefore define $F$ to the
right of $c$ by requiring $F|_{[c,b]}=F_b$ for every such $b$.

If $I$ contains points to the left of $c$, apply the same
construction to $h(t)=-f(2c-t)$ on $\{2c-x:x\in I,\ x\leq c\}$.
Denoting the resulting function by $K$, set $F(x)=K(2c-x)$
for $x<c$. Reflection changes the sign of each secant slope
and preserves pointwise order, so $F$ is least on both sides
of $c$.

For $u<c<v$, the secant slope on $[u,v]$ is a weighted average
of the slopes on $[u,c]$ and $[c,v]$, both of which lie between
$m(u,v)$ and $M(u,v)$. Thus $F$ is the least generalized
primitive on $I$ normalized at $c$. 

Applying the construction
to $-f$ and changing the sign gives the greatest one.
\end{proof}

\begin{ex}
The least and greatest generalized primitives
in Corollary~\ref{cor:arbitrary} need not coincide.
Indeed, let $f$ be the indicator function of the
rationals on $I$ (cf.~\cite[p.~3]{AA}).
Then $m(x,y)=0$ and $M(x,y)=1$ whenever $x<y$.
The generalized primitives of $f$ are precisely the
nondecreasing $1$-Lipschitz functions.
Among those vanishing at $c\in I$, the least is
$x\mapsto\min\{x-c,0\}$ and the greatest is
$x\mapsto\max\{x-c,0\}$.
\end{ex}

\begin{corollary}\label{cor:continuous}
Every continuous function $f\colon I\to\R$ has a primitive on $I$.
\end{corollary}

\begin{proof}
By Corollary~\ref{cor:arbitrary}, $f$ has a 
generalized primitive $F$. Fix $x\in I$. 
By continuity of $f$ at $x$,
$\lim_{y\to x}m(x,y)=\lim_{y\to x}M(x,y)=f(x)$.
By~\eqref{eq:bounds} and the squeeze theorem, 
$F'(x)=f(x)$, with one-sided derivatives at 
any endpoints belonging to $I$.
\end{proof}

\begin{rem}
The proof of Corollary~\ref{cor:continuous} shows
more generally that if $F$ is a generalized primitive
of a locally bounded function $f\colon I\to\R$,
then $F'(x)=f(x)$ at every point $x$ of continuity
of $f$ (see also~\cite[Thm.~3]{AA}
and~\cite[Prop.~2.1]{LP11}).
\end{rem}

\end{document}